\documentclass[11pt,a4paper]{article}

\usepackage[a4paper, margin=2.5cm]{geometry}
\usepackage[utf8]{inputenc}
\usepackage[T1]{fontenc}
\usepackage[english]{babel}
\usepackage{lmodern}
\usepackage{amsmath,amssymb,amsthm}
\usepackage{booktabs}
\usepackage{graphicx}
\usepackage[hidelinks]{hyperref}

\theoremstyle{plain}
\newtheorem{theorem}{Theorem}[section]
\newtheorem{lemma}[theorem]{Lemma}
\newtheorem{corollary}[theorem]{Corollary}

\theoremstyle{definition}
\newtheorem{definition}[theorem]{Definition}
\newtheorem{example}[theorem]{Example}

\theoremstyle{remark}
\newtheorem{remark}[theorem]{Remark}

\title{\textbf{Multi-Step Distributivity in Iterated Logarithmic Operation Hierarchies}}
\author{Uwe Heiber\thanks{University of Erfurt, Germany. E-mail: \texttt{uwe.heiber@uni-erfurt.de}}}
\date{\today}

\begin{document}

\maketitle

\begin{abstract}
In the iterated logarithmic operation hierarchy $\{\mathrm{Op}_m^{(a)}\}_{m \in \mathbb{Z}}$ generated by $f_a(z) = \frac{1}{a}\ln(z)$ ($a > 0$), the classical distributive law holds exclusively between immediately adjacent levels $\mathrm{Op}_m^{(a)}$ and $\mathrm{Op}_{m+1}^{(a)}$. This paper investigates the algebraic coupling of non-adjacent operations $\mathrm{Op}_m^{(a)}$ and $\mathrm{Op}_{m+k}^{(a)}$ across arbitrary level separations $k \ge 1$. For $k \ge 2$, neither an untwisted distributive law nor a diagonal coordinate transformation $(x,y,z) \mapsto (\tau(x),\tau(y),\tau(z))$ can connect these two levels distributively (proved via reduction to Pexider's functional equation). Our main result therefore transforms only the outputs of the higher operation: a continuous injection $\tau$, paired with a binary operation $\tilde{U}$, satisfies the twisted distributive law
\[
\mathrm{Op}_m^{(a)}\bigl[\tau(\mathrm{Op}_{m+k}^{(a)}[x,y]),\, \tau(\mathrm{Op}_{m+k}^{(a)}[x,z])\bigr] = \tau\bigl(\mathrm{Op}_{m+k}^{(a)}[x, \tilde{U}[y,z]]\bigr)
\]
if and only if, on the values of $\mathrm{Op}_{m+k}^{(a)}$,
\[
\tau(x) = f_a^{(-m)}\bigl(c \exp\bigl(\alpha f_a^{(m+k)}(x)\bigr)\bigr), \qquad c, \alpha \neq 0,
\]
and $\tilde{U}$ is addition transported by $x \mapsto \exp\bigl(\alpha f_a^{(m+k)}(x)\bigr)$, subject to explicit range conditions. Choosing the canonical scale normalization $(c, \alpha) = (1, a)$, which is admissible precisely if $m \ge -1$ or $k = 1$, gives the canonical bridge map $\Phi_k := f_a^{(k-1)}$ together with the induced upper addition $\mathrm{Op}_{m+k-1}^{(a)}$. On this basis, we derive the composition law $\Phi_k \circ \Phi_l = \Phi_{k+l-1}$ and prove a pushforward theorem for $k$-step distributivity defects under $\Phi_k$.
\end{abstract}

\section{Introduction}
\label{sec:introduction}

In \cite{heiber2026}, a two-sided infinite hierarchy $\{(\mathcal{D}_m, \mathrm{Op}_m^{(a)})\}_{m \in \mathbb{Z}}$ of commutative and associative binary operations was constructed by iterating the scaled logarithm $f_a(z) = \frac{1}{a}\ln(z)$ ($a > 0$) starting from ordinary addition $\mathrm{Op}_0^{(a)}[x,y] = x + y$:
\[
\mathrm{Op}_m^{(a)}[x,y] = f_a^{(-m)}\!\Bigl(f_a^{(m)}(x) + f_a^{(m)}(y)\Bigr)
\qquad (x,y \in \mathcal{D}_m).
\]
This hierarchy generalizes classical quasi-arithmetic operations in the sense of Kolmogorov, Nagumo, and Acz\'el \cite{aczel1966,kolmogorov1930,nagumo1930} and encompasses the base levels introduced in \cite{heiber2026}, namely \emph{nexumtion} ($m=-1$, closely related to entropic log-sum-exp aggregators \cite{nielsen2016} and Maslov dequantization \cite{litvinov2001}), addition ($m=0$), multiplication ($m=1$), and \emph{athiktion} ($m=2$, which modifies ordinary non-commutative exponentiation via logarithmic conjugation into a commutative and associative operation). We occasionally refer to the subordinate level $m=-2$ briefly as \emph{kaskation}, whereas for $m \ge 3$ we simply speak of level $m$.

While the classical distributive law
\[
\mathrm{Op}_m^{(a)}\bigl[\mathrm{Op}_{m+1}^{(a)}[x,y], \, \mathrm{Op}_{m+1}^{(a)}[x,z]\bigr]
= \mathrm{Op}_{m+1}^{(a)}\bigl[x, \, \mathrm{Op}_m^{(a)}[y,z]\bigr]
\]
for adjacent levels ($k=1$) follows immediately from conjugation by $f_a^{(m)}$, a fundamental structural obstruction arises for non-adjacent levels $U = \mathrm{Op}_m^{(a)}$ and $O_k = \mathrm{Op}_{m+k}^{(a)}$ with level separation $k \ge 2$: between $U$ and $O_k$ lie $k-1$ conjugation steps, so the linear plane of $U$ (generated by $f_a^{(m)}$) and the multiplicative plane of $O_k$ (generated by $f_a^{(m+k-1)}$) no longer coincide.

\paragraph{Related work.}
Commutative operations obtained by exponential conjugation go back to Bennett \cite{bennett1915}, who noted their distributivity between neighbouring levels. Jaramillo \cite{jaramillo2021} studies Bennett's sequence algebraically in exponential fields. Transporting arithmetic operations along bijections is also the basis of non-Diophantine arithmetics \cite{burgin1977,czachor2016}. Equation \eqref{eq:twisted_distributivity_ansatz} has the form of the generalized distributivity equation $F(x,G(y,z)) = H(K(x,y),L(x,z))$, with $F(x,w) = \tau(O_k[x,w])$, $G = \tilde{U}$, $H = U$, and $K = L = \tau \circ O_k$; this equation and its relatives have been studied in the theory of functional equations \cite{aczel1966,belousovhosszu1965,belousov1968}. The present paper does not aim at a new general solution theory for such equations. Its contribution is the analysis of this special case in the two-sided hierarchy of \cite{heiber2026} for arbitrary level separations $k \ge 1$: explicit solutions, the precise level domains and range conditions, and the criterion for the admissibility of the canonical bridge map. To the best of the author's knowledge, this case has not been treated explicitly before.

\paragraph{Central message of the paper.}
For level separations $k \ge 2$, no untwisted or diagonal distributive coupling exists between $\mathrm{Op}_m^{(a)}$ and $\mathrm{Op}_{m+k}^{(a)}$. If, however, one allows a continuous level-transition injection $\tau : \mathcal{D}_{m+k} \to \mathcal{D}_m$ and $m \ge -1$ or $k = 1$, then choosing the canonical scale normalization of the hierarchy yields a structure-preserving coupling generated by the $(k-1)$-fold iterate $\Phi_k := f_a^{(k-1)}$ together with the induced upper addition $\mathrm{Op}_{m+k-1}^{(a)}$.

Specifically, the contributions of this paper are organized as follows:
\begin{enumerate}
\item \textbf{Impossibility of diagonal transformations (Lemma~\ref{lem:impossibility_diagonal} and Example~\ref{ex:failure_m0_k2}):} By reduction to Pexider's functional equation and an asymptotic growth estimate, we prove that for $k \ge 2$ neither an untwisted distributive law nor a diagonal change of variables $(x,y,z) \mapsto (\tau(x), \tau(y), \tau(z))$ can exist between $\mathrm{Op}_m^{(a)}$ and $\mathrm{Op}_{m+k}^{(a)}$.

\item \textbf{Characterization of $\Phi_k = f_a^{(k-1)}$ (Theorem~\ref{thm:uniqueness_twisted_distributivity}, Corollary~\ref{cor:coordinate_transformed_dist}, Examples~\ref{ex:twisted_m0_k2}--\ref{ex:twisted_m_minus1_k2}, and Table~\ref{tab:level_pairs_overview}):} Using Cauchy's functional equation, we determine all continuous solutions $(\tau, \tilde{U})$ of the twisted distributivity ansatz as a two-parameter family $(c, \alpha)$ with explicit range conditions, and show that for $m \ge -1$ or $k = 1$ the choice $(c, \alpha) = (1, a)$ gives the canonical solution $\tau = f_a^{(k-1)} =: \Phi_k$ and $\tilde{U} = \mathrm{Op}_{m+k-1}^{(a)}$.

\item \textbf{Composition and transitivity law (Theorem~\ref{thm:composition_law} and Example~\ref{ex:composition_three_levels}):} When chaining two level separations $k, l \ge 1$, the bridge maps obey the composition law $\Phi_k \circ \Phi_l = \Phi_{k+l-1}$, or equivalently $\Phi_{k+l} = \Phi_k \circ \Phi_2 \circ \Phi_l$, where $\Phi_1 = \mathrm{id}$ is the identity element and $\Phi_2 = f_a$ is the elementary shift operator.

\item \textbf{Pushforward theorem for $k$-step distributivity defects (Subsection~\ref{subsec:pushforward_defects}, Theorem~\ref{thm:pushforward_spread_k}, and Example~\ref{ex:pushforward_m0_k2}):} Whereas the untwisted $k$-step forward defect remains nonlinear for $k \ge 2$, the $\Phi_k$-twisted $k$-step spread $\mathrm{Sp}_{m,k}^{\Phi_k}[x;y,z]$ is mapped under $\Phi_k$ onto the adjacent commutator defect $\mathrm{Sp}_{\mathrm{Op}_{m+1}^{(a)}}[\Phi_k(x);\Phi_k(y),\Phi_k(z)]$.

\item \textbf{Structural context (Appendix~\ref{app:structural_context}):} Finally, we outline the interpretation of $(\mathcal{C}_m, \mathcal{C}_{m+k})$ as a Laplaza-inspired rig analogue \cite{laplaza1972} transported along $\Phi_k$ and compare the construction with non-Diophantine arithmetics \cite{burgin1977,czachor2016} and log-sum-exp structures \cite{litvinov2001,nielsen2016}.
\end{enumerate}

\section{Multi-Step Distributivity and Twisted Bridge Maps}
\label{sec:multistep_distributivity}

Let $\{(\mathcal{D}_m, \mathrm{Op}_m^{(a)})\}_{m \in \mathbb{Z}}$ denote the iterated logarithmic operation hierarchy from \cite{heiber2026} generated by $f_a(z) = \frac{1}{a}\ln(z)$ ($a > 0$), defined by
\begin{equation}\label{eq:op_def_multistep}
\mathrm{Op}_m^{(a)}[x,y] = f_a^{(-m)}\!\Bigl(f_a^{(m)}(x) + f_a^{(m)}(y)\Bigr)
\qquad (x,y \in \mathcal{D}_m).
\end{equation}
For each level $m \in \mathbb{Z}$, the image $I_m := f_a^{(m)}(\mathcal{D}_m) \subseteq \mathbb{R}$ is an open interval closed under ordinary addition ($I_m + I_m \subseteq I_m$); explicitly, $I_m = \mathbb{R}$ for $m \ge 0$ and $I_m = f_a^{(m)}(\mathbb{R}) \subseteq \mathbb{R}_{>0}$ for $m < 0$. Moreover, $d_{\mathrm{Op}_1} = 0 < 1 = d_{\mathrm{Op}_2}$ and the strict monotonicity of $f_a^{-1}(t) = e^{at}$ inductively imply $d_{\mathrm{Op}_{m+1}} = f_a^{-1}(d_{\mathrm{Op}_m}) > d_{\mathrm{Op}_m}$ for all $m \ge 1$, so that $\mathcal{D}_{m+k} \subseteq \mathcal{D}_m$ for all $m \in \mathbb{Z}$ and $k \ge 1$ (with strict inclusion $\mathcal{D}_{m+k} \subsetneq \mathcal{D}_m$ whenever $m+k \ge 1$).

To ground all abstract results in concrete computations, our examples regularly employ the \emph{double-fixed-point calibration} $a = \frac{\ln 2}{2}$ introduced in \cite{heiber2026}. Under this calibration,
\[
f_a(z) = \frac{2}{\ln 2}\ln(z) = 2\log_2(z),
\qquad
f_a^{-1}(u) = 2^{u/2},
\]
with the two fixed points $f_a(2) = 2$ and $f_a(4) = 4$. On the levels $m \in \{-2, -1, 0, 1, 2, 3\}$, this yields the explicit operations:
\begin{align*}
\mathrm{Op}_{-2}^{(a)}[x,y] &= 2\log_2\!\Bigl(2\log_2\bigl(2^{2^{(x/2)-1}} + 2^{2^{(y/2)-1}}\bigr)\Bigr) \\
&\qquad \text{on } \mathcal{D}_{-2} = \mathbb{R} \quad (\text{kaskation}), \\
\mathrm{Op}_{-1}^{(a)}[x,y] &= 2\log_2\!\bigl(2^{x/2} + 2^{y/2}\bigr)
\quad \text{on } \mathcal{D}_{-1} = \mathbb{R} \quad (\text{nexumtion}), \\
\mathrm{Op}_{0}^{(a)}[x,y] &= x + y
\quad \text{on } \mathcal{D}_{0} = \mathbb{R} \quad (\text{addition}), \\
\mathrm{Op}_{1}^{(a)}[x,y] &= x \cdot y
\quad \text{on } \mathcal{D}_{1} = (0, +\infty) \quad (\text{multiplication}), \\
\mathrm{Op}_{2}^{(a)}[x,y] &= 2^{2\log_2(x)\log_2(y)} = x^{2\log_2(y)}
\quad \text{on } \mathcal{D}_{2} = (1, +\infty) \quad (\text{athiktion}), \\
\mathrm{Op}_{3}^{(a)}[x,y] &= 2^{2^{2\log_2(2\log_2 x)\log_2(2\log_2 y) - 1}} \\
&\qquad \text{on } \mathcal{D}_{3} = (\sqrt{2}, +\infty) \quad (\text{level } 3).
\end{align*}
Here, athiktion $\mathrm{Op}_2^{(a)}[x,y] = x^{2\log_2(y)} = y^{2\log_2(x)}$ realizes the commutative and associative modification of ordinary non-commutative exponentiation introduced in \cite{heiber2026}.

\subsection{Impossibility of Untwisted and Diagonal Distributivity for \texorpdfstring{$k \ge 2$}{k >= 2}}

For adjacent levels $U := \mathrm{Op}_m^{(a)}$ and $O_1 := \mathrm{Op}_{m+1}^{(a)}$, conjugation by $f_a^{(m)}$ immediately gives the classical distributive law
\[
U\bigl[O_1[x,y], \, O_1[x,z]\bigr] = O_1\bigl[x, \, U[y,z]\bigr].
\]
When $U = \mathrm{Op}_m^{(a)}$ and $O_k := \mathrm{Op}_{m+k}^{(a)}$ are separated by $k \ge 2$ hierarchy levels, however, both untwisted laws and uniform diagonal coordinate transformations fail:

\begin{lemma}[Impossibility of untwisted and diagonal distributivity for $k \ge 2$]\label{lem:impossibility_diagonal}
Let $m \in \mathbb{Z}$, $k \in \mathbb{N}$ with $k \ge 2$, $a > 0$, $U = \mathrm{Op}_m^{(a)}$, and $O_k = \mathrm{Op}_{m+k}^{(a)}$. Then:
\begin{enumerate}
\item[(i)] There exists no continuous map $\tau : \mathcal{D}_{m+k} \to \mathcal{D}_{m+k}$ satisfying the range condition
\[
U\bigl[\tau(\mathcal{D}_{m+k}), \, \tau(\mathcal{D}_{m+k})\bigr] \subseteq \mathcal{D}_{m+k}
\]
and the diagonal distributivity equation
\begin{equation}\label{eq:diagonal_dist_right}
\begin{aligned}
U\bigl[O_k[x,y], \, O_k[x,z]\bigr]
&= O_k\Bigl[\tau(x), \, U\bigl[\tau(y), \tau(z)\bigr]\Bigr] \\
&\qquad (\forall x,y,z \in \mathcal{D}_{m+k}).
\end{aligned}
\end{equation}
In particular, for $\tau = \mathrm{id}_{\mathcal{D}_{m+k}}$, no untwisted distributive law $U[O_k[x,y], O_k[x,z]] = O_k[x, U[y,z]]$ holds.

\item[(ii)] Likewise, there exists no continuous injection $\tau : \mathcal{D}_{m+k} \to \mathcal{D}_{m+k}$ satisfying the range condition
\[
U\bigl[\tau(\mathcal{D}_{m+k}), \, \tau(\mathcal{D}_{m+k})\bigr] \subseteq \mathcal{D}_{m+k}
\]
and the symmetric diagonal distributivity equation
\begin{equation}\label{eq:diagonal_dist_both}
\begin{aligned}
U\Bigl[\tau\bigl(O_k[x,y]\bigr), \, \tau\bigl(O_k[x,z]\bigr)\Bigr]
&= O_k\Bigl[\tau(x), \, U\bigl[\tau(y), \tau(z)\bigr]\Bigr] \\
&\qquad (\forall x,y,z \in \mathcal{D}_{m+k}).
\end{aligned}
\end{equation}
\end{enumerate}
\end{lemma}

\begin{proof}
Write $g := f_a^{-(k)} : \mathbb{R} \to \mathbb{R}_{>0}$, so that $g$ is smooth, strictly increasing, and satisfies $f_a^{(m)} = g \circ f_a^{(m+k)}$ on $\mathcal{D}_{m+k}$. Setting $u := f_a^{(m+k)}(x)$, $v := f_a^{(m+k)}(y)$, and $w := f_a^{(m+k)}(z)$ in $I_{m+k} = f_a^{(m+k)}(\mathcal{D}_{m+k})$, we have $f_a^{(m+k)}(O_k[x,y]) = u + v$.

\emph{Proof of (i):} Suppose $\tau : \mathcal{D}_{m+k} \to \mathcal{D}_{m+k}$ is continuous and satisfies \eqref{eq:diagonal_dist_right}. Defining $\tilde{\tau} := f_a^{(m+k)} \circ \tau \circ f_a^{-(m+k)} : I_{m+k} \to I_{m+k}$, applying $f_a^{(m)}$ to both sides of \eqref{eq:diagonal_dist_right} yields
\[
g(u+v) + g(u+w)
= g\!\Bigl(\tilde{\tau}(u) + f_a^{(m+k)}\bigl(U[\tau(y), \tau(z)]\bigr)\Bigr).
\]
Since $f_a^{(m)}\bigl(U[\tau(y), \tau(z)]\bigr) = g(\tilde{\tau}(v)) + g(\tilde{\tau}(w))$, applying $g^{-1} = f_a^{(k)}$ gives
\[
f_a^{(m+k)}\bigl(U[\tau(y), \tau(z)]\bigr)
= g^{-1}\bigl(g(\tilde{\tau}(v)) + g(\tilde{\tau}(w))\bigr).
\]
Setting $v = w \in I_{m+k}$ and applying $g^{-1}$ to the preceding equation, we obtain
\begin{equation}\label{eq:pexider_diag_i}
g^{-1}\bigl(2 g(u+v)\bigr) = \tilde{\tau}(u) + g^{-1}\bigl(2 g(\tilde{\tau}(v))\bigr)
\qquad (\forall u,v \in I_{m+k}).
\end{equation}
This is a Pexider functional equation $F(u+v) = A(u) + B(v)$ for the continuous functions $F(t) := g^{-1}(2 g(t))$, $A(u) := \tilde{\tau}(u)$, and $B(v) := g^{-1}(2 g(\tilde{\tau}(v)))$ on the open interval $I_{m+k}$. Consequently, $F$ is affine on $I_{m+k} + I_{m+k}$ \cite{aczel1966}; that is, there exist $\gamma, \delta \in \mathbb{R}$ with $g^{-1}(2 g(t)) = \gamma t + \delta$, hence
\begin{equation}\label{eq:doubling_shift_impossible}
2 g(t) = g(\gamma t + \delta)
\qquad (\forall t \in I_{m+k} + I_{m+k}).
\end{equation}
Since $k \ge 2$, we may write $g = f_a^{-(k)}$ as $g(t) = \exp\bigl(a \, h_{k-1}(t)\bigr)$, where $h_{k-1} := f_a^{-(k-1)}$ is smooth, strictly increasing, and satisfies $h'_{k-1}(t) \to +\infty$ as $t \to +\infty$ (for $k = 2$, $h'_1(t) = a e^{at}$; for $k > 2$, this follows inductively from $h'_{j+1}(t) = a e^{a h_j(t)} h'_j(t)$). Taking logarithms in \eqref{eq:doubling_shift_impossible} gives
\[
h_{k-1}(\gamma t + \delta) - h_{k-1}(t) = \frac{\ln 2}{a} > 0
\qquad (\forall t \in I_{m+k} + I_{m+k}).
\]
Since $h_{k-1}$ is strictly increasing, this forces $\gamma t + \delta > t$ for all large $t$, so $\gamma \ge 1$. If $\gamma > 1$, then $\gamma t + \delta \ge t + 1$ for all large $t$; if $\gamma = 1$, then $\delta > 0$. Setting $\eta := 1$ in the first case and $\eta := \delta$ in the second, the mean value theorem gives for all large $t$ some $\xi_t > t$ with
\[
\frac{\ln 2}{a} \ge h_{k-1}(t + \eta) - h_{k-1}(t) = \eta\, h'_{k-1}(\xi_t) \xrightarrow{t \to +\infty} +\infty,
\]
a contradiction.

\emph{Proof of (ii):} Suppose $\tau : \mathcal{D}_{m+k} \to \mathcal{D}_{m+k}$ is a continuous injection satisfying \eqref{eq:diagonal_dist_both}. Set $\tilde{\tau} := f_a^{(m+k)} \circ \tau \circ f_a^{-(m+k)} : I_{m+k} \to I_{m+k}$ and $\psi := f_a^{(m)} \circ \tau \circ f_a^{-(m+k)} = g \circ \tilde{\tau}$. Applying $f_a^{(m)}$ to \eqref{eq:diagonal_dist_both} at $v = w \in I_{m+k}$ yields
\[
g^{-1}\bigl(2\psi(u+v)\bigr) = \tilde{\tau}(u) + g^{-1}\bigl(2\psi(v)\bigr)
\qquad (\forall u,v \in I_{m+k}).
\]
By Pexider's equation, $g^{-1}(2\psi(t)) = \gamma t + \delta$ on $I_{m+k} + I_{m+k}$, and comparison of both sides gives $\tilde{\tau}(u) = \gamma u$, where $\gamma \neq 0$ since $\tau$ is injective. Hence $2 g(s) = g(s + \delta)$ for all $s \in \gamma (I_{m+k} + I_{m+k})$. If this set is unbounded above, then $\delta > 0$ and the estimate of Part~(i) gives a contradiction. Otherwise $\gamma < 0$, which requires $I_{m+k} = \mathbb{R}$; letting $s \to -\infty$, where $g(s) \to f_a^{-(k-1)}(0) > 0$, gives $1 = 2$ in the limit, again a contradiction.
\end{proof}

\begin{example}[Failure of untwisted distributivity for $m=0$ and $k=2$]\label{ex:failure_m0_k2}
Consider $a = \frac{\ln 2}{2}$, $U = \mathrm{Op}_0^{(a)} = +$, and $O_2 = \mathrm{Op}_2^{(a)}[x,y] = 2^{2\log_2(x)\log_2(y)}$ on $\mathcal{D}_2 = (1, +\infty)$. For the triple $(x,y,z) = (2,2,4) \in \mathcal{D}_2^3$, the left-hand side of the untwisted ansatz yields
\[
O_2[2,2] = 2^{2 \cdot 1 \cdot 1} = 4,
\qquad
O_2[2,4] = 2^{2 \cdot 1 \cdot 2} = 16,
\]
and hence $U[O_2[2,2], O_2[2,4]] = 4 + 16 = 20$. On the right-hand side, by contrast, $U[2,4] = 2 + 4 = 6$ and therefore
\[
O_2[2,6] = 2^{2 \cdot 1 \cdot \log_2(6)} = 2^{2\log_2(6)} = 6^2 = 36 \neq 20.
\]
The discrepancy is structural: addition $U$ acts linearly on the values themselves, whereas athiktion $O_2$ becomes additive only after twofold application of $f_a$.
\end{example}

By Lemma~\ref{lem:impossibility_diagonal}, bridging a level separation $k \ge 1$ in an algebraically consistent way suggests using instead a level-transition injection $\tau : \mathcal{D}_{m+k} \to \mathcal{D}_m$ transforming only the intermediate outputs of $O_k$, paired with a pulled-back additive operation $\tilde{U}$ on $\mathcal{D}_{m+k}$:
\begin{equation}\label{eq:twisted_distributivity_ansatz}
\begin{aligned}
U\Bigl[\tau\bigl(O_k[x,y]\bigr), \, \tau\bigl(O_k[x,z]\bigr)\Bigr]
&= \tau\Bigl(O_k\bigl[x, \, \tilde{U}[y,z]\bigr]\Bigr) \\
&\qquad (\forall x,y,z \in \mathcal{D}_{m+k}).
\end{aligned}
\end{equation}

\subsection{Characterization of \texorpdfstring{$\Phi_k$}{Phi\_k}-Twisted Multi-Step Distributivity}

\begin{theorem}[Characterization of multi-step twisted distributivity]\label{thm:uniqueness_twisted_distributivity}
Let $m \in \mathbb{Z}$, $k \in \mathbb{N}$ ($k \ge 1$), $U = \mathrm{Op}_m^{(a)}$, $O_k = \mathrm{Op}_{m+k}^{(a)}$, and let $O_k[\mathcal{D}_{m+k}, \mathcal{D}_{m+k}]$ denote the set of values of $O_k$. (This set equals $\mathcal{D}_{m+k}$ if $m+k \ge -1$ and is a proper subset otherwise.) A continuous injection $\tau : \mathcal{D}_{m+k} \to \mathcal{D}_m$ and a binary operation $\tilde{U} : \mathcal{D}_{m+k} \times \mathcal{D}_{m+k} \to \mathcal{D}_{m+k}$ satisfy the twisted distributivity equation \eqref{eq:twisted_distributivity_ansatz} for all $x,y,z \in \mathcal{D}_{m+k}$ if and only if there exist constants $c, \alpha \in \mathbb{R} \setminus \{0\}$ such that \eqref{eq:tau_general_solution} holds for all $x \in O_k[\mathcal{D}_{m+k}, \mathcal{D}_{m+k}]$ and \eqref{eq:Utilde_general_solution} holds for all $y, z \in \mathcal{D}_{m+k}$, where both right-hand sides are required to be defined with values in $\mathcal{D}_m$ and $\mathcal{D}_{m+k}$, respectively:
\begin{align}
\tau(x) &= f_a^{(-m)}\!\Bigl(c \exp\bigl(\alpha f_a^{(m+k)}(x)\bigr)\Bigr), \label{eq:tau_general_solution} \\
\tilde{U}[y,z] &= f_a^{-(m+k)}\!\biggl(\frac{1}{\alpha}\ln\Bigl(\exp\bigl(\alpha f_a^{(m+k)}(y)\bigr) \notag \\
&\qquad\qquad\qquad\qquad + \exp\bigl(\alpha f_a^{(m+k)}(z)\bigr)\Bigr)\biggr). \label{eq:Utilde_general_solution}
\end{align}
With $(c, \alpha) = (1, a)$, formula \eqref{eq:tau_general_solution} defines $\tau$ on all of $\mathcal{D}_{m+k}$ with values in $\mathcal{D}_m$, and \eqref{eq:Utilde_general_solution} has values in $\mathcal{D}_{m+k}$, if and only if $m \ge -1$ or $k = 1$. In that case it gives the canonical solution
\begin{equation}\label{eq:canonical_phi_k}
\tau = f_a^{(k-1)} =: \Phi_k \qquad \text{and} \qquad \tilde{U} = \mathrm{Op}_{m+k-1}^{(a)}.
\end{equation}
\end{theorem}

\begin{proof}
Introduce the linearizing coordinates $u := f_a^{(m+k)}(x)$, $v := f_a^{(m+k)}(y)$, and $w := f_a^{(m+k)}(z)$ in the open interval $I_{m+k} = f_a^{(m+k)}(\mathcal{D}_{m+k})$, so that $f_a^{(m+k)}(O_k[x,y]) = u + v$, and define the conjugated maps
\begin{align*}
\psi &:= f_a^{(m)} \circ \tau \circ f_a^{-(m+k)} : I_{m+k} \longrightarrow I_m, \\
\hat{U}[v,w] &:= f_a^{(m+k)}\!\Bigl(\tilde{U}\bigl[f_a^{-(m+k)}(v), \, f_a^{-(m+k)}(w)\bigr]\Bigr) \in I_{m+k}.
\end{align*}
Since $f_a^{(m)}$ and $f_a^{(m+k)}$ are homeomorphisms onto $I_m$ and $I_{m+k}$, respectively, $\psi$ is a continuous injection on an open interval and hence strictly monotone. Applying $f_a^{(m)}$ to both sides of \eqref{eq:twisted_distributivity_ansatz} and using $f_a^{(m)}(U[A,B]) = f_a^{(m)}(A) + f_a^{(m)}(B)$ yields the functional equation
\begin{equation}\label{eq:cauchy_twisted_fe}
\psi(u + v) + \psi(u + w) = \psi\bigl(u + \hat{U}[v,w]\bigr)
\qquad (\forall u,v,w \in I_{m+k}).
\end{equation}

Fix an arbitrary base point $u_0 \in I_{m+k}$ and set $\psi_{u_0}(v) := \psi(u_0 + v)$ for $v \in I_{m+k}$. Because $I_{m+k}$ is closed under addition, $\psi_{u_0}$ maps $I_{m+k}$ homeomorphically onto an open subinterval $J_{u_0} := \psi(u_0 + I_{m+k}) \subseteq I_m$. Setting $u = u_0$ in \eqref{eq:cauchy_twisted_fe} gives
\begin{equation}\label{eq:psi_u0_additivity}
\psi_{u_0}(v) + \psi_{u_0}(w) = \psi_{u_0}\bigl(\hat{U}[v,w]\bigr)
\qquad (\forall v,w \in I_{m+k}).
\end{equation}
In particular, $J_{u_0}$ is closed under addition ($J_{u_0} + J_{u_0} \subseteq J_{u_0}$), and $\hat{U}$ is uniquely determined by $\psi_{u_0}$ via
\begin{equation}\label{eq:Uhat_from_psi}
\hat{U}[v,w] = \psi_{u_0}^{-1}\bigl(\psi_{u_0}(v) + \psi_{u_0}(w)\bigr).
\end{equation}

For any $s > 0$, we have $u_0 + s \in I_{m+k}$, since $I_{m+k}$ is either $\mathbb{R}$ or an upward-unbounded half-line $(b, +\infty)$ ($b \ge 0$). Substituting $u = u_0 + s$ together with \eqref{eq:Uhat_from_psi} into \eqref{eq:cauchy_twisted_fe} and writing $p := \psi_{u_0}(v) \in J_{u_0}$ and $q := \psi_{u_0}(w) \in J_{u_0}$, the continuous function $T_s : J_{u_0} \to I_m$ defined by $T_s(p) := \psi\bigl(u_0 + s + \psi_{u_0}^{-1}(p)\bigr)$ satisfies Cauchy's functional equation
\begin{equation}\label{eq:cauchy_on_Ju0}
T_s(p + q) = T_s(p) + T_s(q)
\qquad (\forall p,q \in J_{u_0}).
\end{equation}
Since $J_{u_0}$ is a non-empty open interval closed under addition, every continuous solution of \eqref{eq:cauchy_on_Ju0} on $J_{u_0}$ is linear \cite{aczel1966}; thus there exists a scalar $\lambda(s) \in \mathbb{R}$ such that $T_s(p) = \lambda(s) p$ for all $p \in J_{u_0}$, i.e.,
\begin{equation}\label{eq:multiplicative_shift}
\psi(u_0 + s + v) = \lambda(s)\,\psi(u_0 + v)
\qquad (\forall v \in I_{m+k}, \; \forall s > 0).
\end{equation}
Injectivity of $\psi$ implies $\lambda(s) \neq 0$ for all $s > 0$. Moreover, evaluating $\psi(u_0 + s_1 + s_2 + v)$ in two ways for arbitrary $s_1, s_2 > 0$ yields $\lambda(s_1 + s_2) = \lambda(s_1)\lambda(s_2)$. Since $\lambda : (0, +\infty) \to \mathbb{R}\setminus\{0\}$ is continuous, there exists $\alpha \in \mathbb{R}$ such that $\lambda(s) = e^{\alpha s}$ for all $s > 0$, and strict monotonicity of $\psi$ excludes $\alpha = 0$.

Fixing $v_0 \in I_{m+k}$ and writing $t = u_0 + v_0 + s$ for $s > 0$, \eqref{eq:multiplicative_shift} yields $\psi(t) = c e^{\alpha t}$ on $(u_0 + v_0, +\infty)$ with $c := \psi(u_0 + v_0)e^{-\alpha(u_0 + v_0)} \neq 0$. These half-lines overlap for different choices of $u_0, v_0 \in I_{m+k}$, so $c$ and $\alpha$ do not depend on this choice, and $\psi(t) = c e^{\alpha t}$ on their union $I_{m+k} + I_{m+k}$. The equation does not involve $\psi$ outside this set.

Transforming back via $\tau = f_a^{(-m)} \circ \psi \circ f_a^{(m+k)}$ directly produces \eqref{eq:tau_general_solution}. Substituting $\psi_{u_0}(v) = c e^{\alpha(u_0 + v)}$ into \eqref{eq:Uhat_from_psi} cancels the prefactor $c e^{\alpha u_0}$ and gives $\hat{U}[v,w] = \frac{1}{\alpha}\ln(e^{\alpha v} + e^{\alpha w})$, which upon conjugation by $f_a^{(m+k)}$ yields \eqref{eq:Utilde_general_solution}. Conversely, whenever the range conditions hold, direct substitution of $\psi(t) = c e^{\alpha t}$ confirms that \eqref{eq:tau_general_solution}--\eqref{eq:Utilde_general_solution} solve \eqref{eq:cauchy_twisted_fe}; on $\mathcal{D}_{m+k} \setminus O_k[\mathcal{D}_{m+k}, \mathcal{D}_{m+k}]$, $\tau$ only has to remain a continuous injection into $\mathcal{D}_m$.

It remains to discuss $(c, \alpha) = (1, a)$, that is, $\psi(t) = e^{at}$. The condition on $\tilde{U}$ holds since $\alpha > 0$. The condition $\psi(I_{m+k}) \subseteq I_m$ holds for $m \ge 0$ (where $I_m = \mathbb{R}$) and for $m = -1$ (where $I_{-1} = (0, +\infty)$). For $m \le -2$ and $k = 1$ it holds because $f_a^{-1}(I_{m+1}) = I_m$. For $m \le -2$ and $k \ge 2$ it fails: $I_m = (\beta_m, +\infty)$ with $\beta_m \ge 1$, whereas $e^{a I_{m+k}}$ contains values not exceeding $\beta_m$. In the admissible cases,
\[
\tau = f_a^{(-m)} \circ f_a^{-1} \circ f_a^{(m+k)} = f_a^{(k-1)} = \Phi_k,
\]
and \eqref{eq:Utilde_general_solution} simplifies to
\[
\tilde{U}[y,z]
= f_a^{-(m+k)}\!\Bigl(f_a\bigl(f_a^{(m+k-1)}(y) + f_a^{(m+k-1)}(z)\bigr)\Bigr)
= \mathrm{Op}_{m+k-1}^{(a)}[y,z].
\]
\end{proof}

\begin{remark}[Role of the two parameters $(c, \alpha)$]\label{rem:two_parameter_family}
In \eqref{eq:tau_general_solution}--\eqref{eq:Utilde_general_solution}, $\alpha$ replaces the parameter $a$ in the last exponential step only, and $c$ rescales the value of $\tau$ in the linear chart $f_a^{(m)}$. The admissible values depend on the levels: $\alpha < 0$ is possible only if $m+k \ge 0$; for $m \ge 0$ every $c \neq 0$ is admissible; for $m = -1$ one needs $c > 0$; and for $m \le -2$ one needs $m+k \le -1$, $\alpha > 0$, and $c$ sufficiently large. The choice $(c, \alpha) = (1, a)$ keeps the scale parameter of the hierarchy unchanged. It is a normalization and is not forced by distributivity.
\end{remark}

\begin{corollary}[Coordinate-transformed multi-step distributivity]\label{cor:coordinate_transformed_dist}
Let $m \ge -1$ or $k = 1$. In the transformed coordinates $(X, Y, Z) := \bigl(\Phi_k(x), \Phi_k(y), \Phi_k(z)\bigr) \in \mathcal{D}_{m+1}^3$, the $\Phi_k$-twisted distributive law
\begin{equation}\label{eq:canonical_twisted_dist}
\begin{aligned}
&\mathrm{Op}_m^{(a)}\Bigl[\Phi_k\bigl(\mathrm{Op}_{m+k}^{(a)}[x,y]\bigr), \, \Phi_k\bigl(\mathrm{Op}_{m+k}^{(a)}[x,z]\bigr)\Bigr] \\
&\qquad = \Phi_k\Bigl(\mathrm{Op}_{m+k}^{(a)}\bigl[x, \, \mathrm{Op}_{m+k-1}^{(a)}[y,z]\bigr]\Bigr)
\end{aligned}
\end{equation}
is equivalent to the adjacent-level distributive law
\begin{equation}\label{eq:adjacent_reduced_dist}
\mathrm{Op}_m^{(a)}\bigl[\mathrm{Op}_{m+1}^{(a)}[X,Y], \mathrm{Op}_{m+1}^{(a)}[X,Z]\bigr]
= \mathrm{Op}_{m+1}^{(a)}\bigl[X, \mathrm{Op}_m^{(a)}[Y,Z]\bigr].
\end{equation}
\end{corollary}

\begin{example}[$\Phi_2$-twisted distributivity between addition and athiktion ($m=0, k=2$)]\label{ex:twisted_m0_k2}
We revisit Example~\ref{ex:failure_m0_k2} with $a = \frac{\ln 2}{2}$, $U = \mathrm{Op}_0^{(a)} = +$, and $O_2 = \mathrm{Op}_2^{(a)}$. By Theorem~\ref{thm:uniqueness_twisted_distributivity}, the canonical bridge map is
\[
\Phi_2 = f_a^{(2-1)} = f_a : \mathcal{D}_2 = (1, +\infty) \longrightarrow \mathcal{D}_1 = (0, +\infty),
\qquad
\Phi_2(t) = 2\log_2(t),
\]
and the induced upper addition is $\tilde{U} = \mathrm{Op}_{0+2-1}^{(a)} = \mathrm{Op}_1^{(a)} = \cdot$ (ordinary multiplication). Equation \eqref{eq:canonical_twisted_dist} then reads explicitly:
\[
\Phi_2\bigl(O_2[x,y]\bigr) + \Phi_2\bigl(O_2[x,z]\bigr)
= \Phi_2\bigl(O_2[x, \, y \cdot z]\bigr)
\qquad (\forall x,y,z > 1).
\]
For $(x,y,z) = (2,2,4)$, both sides evaluate directly to $12$:
\begin{align*}
\text{Left-hand side:} &\quad \Phi_2(O_2[2,2]) + \Phi_2(O_2[2,4]) \\
&\quad = \Phi_2(4) + \Phi_2(16) = 2\log_2(4) + 2\log_2(16) = 4 + 8 = 12, \\[0.3em]
\text{Right-hand side:} &\quad \Phi_2\bigl(O_2[2, \, 2 \cdot 4]\bigr) = \Phi_2(O_2[2,8]) \\
&\quad = \Phi_2\!\bigl(2^{2 \cdot 1 \cdot 3}\bigr) = \Phi_2(64) = 2\log_2(64) = 12.
\end{align*}
In the transformed coordinates $(X,Y,Z) = (\Phi_2(2), \Phi_2(2), \Phi_2(4)) = (2,2,4)$, Corollary~\ref{cor:coordinate_transformed_dist} reduces this identity directly to $2 \cdot 2 + 2 \cdot 4 = 2 \cdot (2 + 4) = 12$.
\end{example}

\begin{example}[$\Phi_2$-twisted distributivity in the sub-additive regime ($m=-1, k=2$)]\label{ex:twisted_m_minus1_k2}
Theorem~\ref{thm:uniqueness_twisted_distributivity} also applies to the level $m = -1$. Setting $m = -1$, $k = 2$, and $a = \frac{\ln 2}{2}$ couples nexumtion $U = \mathrm{Op}_{-1}^{(a)}[A,B] = 2\log_2(2^{A/2} + 2^{B/2})$ with multiplication $O_2 = \mathrm{Op}_{1}^{(a)} = \cdot$ on $\mathcal{D}_1 = (0, +\infty)$. Here $\Phi_2 = f_a : (0, +\infty) \to \mathbb{R}$ and $\tilde{U} = \mathrm{Op}_0^{(a)} = +$, so \eqref{eq:canonical_twisted_dist} takes the form
\[
\mathrm{Op}_{-1}^{(a)}\Bigl[\Phi_2(x \cdot y), \, \Phi_2(x \cdot z)\Bigr]
= \Phi_2\bigl(x \cdot (y + z)\bigr)
\qquad (\forall x,y,z > 0).
\]
For $(x,y,z) = (2,1,3)$, we have $\Phi_2(2 \cdot 1) = 2$ and $\Phi_2(2 \cdot 3) = 2\log_2(6)$, so the left-hand side gives
\[
\mathrm{Op}_{-1}^{(a)}\bigl[2, \, 2\log_2(6)\bigr]
= 2\log_2\!\bigl(2^{2/2} + 2^{\log_2(6)}\bigr)
= 2\log_2(2 + 6)
= 2\log_2(8) = 6,
\]
matching $\Phi_2(2 \cdot (1 + 3)) = \Phi_2(8) = 6$. Thus, $\Phi_2$-twisted distributivity of nexumtion over multiplication is precisely the logarithmic image of the classical distributive law $xy + xz = x(y+z)$.
\end{example}

\subsection{Composition Law Across Three Hierarchy Levels}
\label{subsec:composition_law}

Considering three hierarchy levels $m$, $m+k$, and $m+k+l$ ($k, l \ge 1$), the composition of the bridge maps $\Phi_k$ and $\Phi_l$ obeys a structural composition law featuring a characteristic index shift by $1$:

\begin{theorem}[Composition and transitivity law of bridge maps]\label{thm:composition_law}
Let $m \ge -1$ and $k, l \in \mathbb{N}$ ($k, l \ge 1$). For the bridge maps $\Phi_r := f_a^{(r-1)} : \mathcal{D}_{m+r} \to \mathcal{D}_{m+1}$ ($r \ge 1$), the following hold:
\begin{enumerate}
\item[(i)] \textbf{Composition on $\mathcal{D}_{m+k+l-1}$ and step addition:}
\begin{equation}\label{eq:phi_composition_laws}
\begin{aligned}
\Phi_k \circ \Phi_l &= \Phi_{k+l-1}
\qquad \text{and equivalently} \\
\Phi_{k+l} &= \Phi_k \circ f_a \circ \Phi_l = \Phi_k \circ \Phi_2 \circ \Phi_l
\end{aligned}
\end{equation}
on $\mathcal{D}_{m+k+l}$. In particular, $\Phi_1 = \mathrm{id}$ is the identity element of composition ($\Phi_1 \circ \Phi_1 = \Phi_1$), while $\Phi_2 = f_a$ is the elementary shift operator generating all higher bridge maps by iteration:
\begin{equation}\label{eq:phi_generated_by_phi2}
\begin{aligned}
\Phi_k &= \Phi_2^{(k-1)} \qquad (\forall k \ge 1), \\
\Phi_2 &= \Phi_1 \circ \Phi_2 \circ \Phi_1, \qquad \Phi_3 = \Phi_2 \circ \Phi_2.
\end{aligned}
\end{equation}

\item[(ii)] \textbf{Pure step-count parametrization:} Defining the shifted operators $\Psi_r := \Phi_{r+1} = f_a^{(r)}$ ($r \ge 0$), one obtains without index shift the commutative semigroup law
\begin{equation}\label{eq:psi_semigroup}
\begin{aligned}
\Psi_{r+s} &= \Psi_r \circ \Psi_s \qquad (\forall r, s \ge 0), \\
\Psi_0 &= \mathrm{id}, \qquad \Psi_1 = \Phi_2 = f_a, \qquad \Psi_2 = \Psi_1 \circ \Psi_1 = \Phi_3.
\end{aligned}
\end{equation}

\item[(iii)] \textbf{Three-level transitivity of distributivity:} For all $x,y,z \in \mathcal{D}_{m+k+l}$, the $\Phi_{k+l}$-twisted distributivity between $\mathrm{Op}_m^{(a)}$ and $\mathrm{Op}_{m+k+l}^{(a)}$ factors across the intermediate level $m+k$ as
\begin{equation}\label{eq:three_level_transitivity}
\begin{aligned}
&\mathrm{Op}_m^{(a)}\Bigl[\Phi_{k+l}\bigl(\mathrm{Op}_{m+k+l}^{(a)}[x,y]\bigr), \, \Phi_{k+l}\bigl(\mathrm{Op}_{m+k+l}^{(a)}[x,z]\bigr)\Bigr] \\
&\qquad = (\Phi_k \circ \Phi_2 \circ \Phi_l)\Bigl(\mathrm{Op}_{m+k+l}^{(a)}\bigl[x, \, \mathrm{Op}_{m+k+l-1}^{(a)}[y,z]\bigr]\Bigr).
\end{aligned}
\end{equation}
\end{enumerate}
\end{theorem}

\begin{proof}
\emph{Proof of (i):} By \eqref{eq:canonical_phi_k}, $\Phi_k = f_a^{(k-1)}$ and $\Phi_l = f_a^{(l-1)}$. Since the iterates of the homeomorphism $f_a$ satisfy $f_a^{(p)} \circ f_a^{(q)} = f_a^{(p+q)}$ for all $p,q \in \mathbb{Z}$ (on the respective domains $\mathcal{D}_{m+k+l-1}$ and $\mathcal{D}_{m+k+l}$), it follows immediately that
\[
(\Phi_k \circ \Phi_l)(t) = f_a^{(k-1)}\bigl(f_a^{(l-1)}(t)\bigr) = f_a^{(k+l-2)}(t) = \Phi_{k+l-1}(t).
\]
Inserting $\Phi_2 = f_a^{(1)} = f_a$ yields $\Phi_k \circ \Phi_2 \circ \Phi_l = f_a^{(k-1)} \circ f_a^{(1)} \circ f_a^{(l-1)} = f_a^{(k+l-1)} = \Phi_{k+l}$. The special cases in \eqref{eq:phi_generated_by_phi2} follow directly for $k=1$ and $k=2$.

\emph{Proof of (ii) and (iii):} With $\Psi_r = \Phi_{r+1} = f_a^{(r)}$, we have $\Psi_r \circ \Psi_s = f_a^{(r)} \circ f_a^{(s)} = f_a^{(r+s)} = \Psi_{r+s}$. Equation \eqref{eq:three_level_transitivity} follows by substituting $\Phi_{k+l} = \Phi_k \circ \Phi_2 \circ \Phi_l$ into Theorem~\ref{thm:uniqueness_twisted_distributivity}.
\end{proof}

\begin{remark}[Geometric interpretation of the index shift]\label{rem:index_shift_explanation}
Because $\Phi_l : \mathcal{D}_{m+k+l} \to \mathcal{D}_{m+k+1}$ maps the top level $m+k+l$ onto the \emph{adjacent} level $m+k+1$ above $m+k$ (forming the pair $(\mathrm{Op}_{m+k}^{(a)}, \mathrm{Op}_{m+k+1}^{(a)})$), one additional elementary shift $\Phi_2 = f_a : \mathcal{D}_{m+k+1} \to \mathcal{D}_{m+k}$ is needed before $\Phi_k : \mathcal{D}_{m+k} \to \mathcal{D}_{m+1}$ acts. Conversely, $\Phi_1 = \mathrm{id}$ leaves adjacent levels unchanged ($\Phi_1 \circ \Phi_1 = \Phi_1$).
\end{remark}

\begin{example}[Three-level transitivity for $(m, m+k, m+k+l) = (-1, 1, 2)$]\label{ex:composition_three_levels}
For $a = \frac{\ln 2}{2}$, consider $m = -1$ (nexumtion $\mathrm{Op}_{-1}^{(a)}$), $m+k = 1$ (multiplication $\mathrm{Op}_1^{(a)} = \cdot$, $k = 2$), and $m+k+l = 2$ (athiktion $\mathrm{Op}_2^{(a)}$, $l = 1$, total separation $k+l = 3$). By Theorem~\ref{thm:composition_law}, $\Phi_3 = \Phi_2 \circ \Phi_2 \circ \Phi_1 = f_a^{(2)} : \mathcal{D}_2 \to \mathcal{D}_0$ and $\tilde{U} = \mathrm{Op}_1^{(a)} = \cdot$. For $(x,y,z) = (2,2,4) \in \mathcal{D}_2^3$, we first compute on level $2$ that $\mathrm{Op}_2^{(a)}[2,2] = 4$, $\mathrm{Op}_2^{(a)}[2,4] = 16$, and $\mathrm{Op}_2^{(a)}[2, \, 2 \cdot 4] = 64$. Applying $\Phi_3 = \Phi_2 \circ \Phi_2$ step by step yields
\begin{align*}
\Phi_2(4) &= 4, & \Phi_2(16) &= 8, & \Phi_2(64) &= 12, \\
\Phi_3(4) &= 4, & \Phi_3(16) &= 6, & \Phi_3(64) &= 2\log_2(12).
\end{align*}
Substituting into \eqref{eq:three_level_transitivity} confirms exact equality on both sides:
\[
\mathrm{Op}_{-1}^{(a)}\bigl[\Phi_3(4), \, \Phi_3(16)\bigr]
= \mathrm{Op}_{-1}^{(a)}[4, 6]
= 2\log_2(4 + 8)
= 2\log_2(12)
= \Phi_3(64).
\]
\end{example}

Table~\ref{tab:level_pairs_overview} summarizes the resulting bridge maps $\Phi_k$, induced upper additions $\tilde{U}$, and neutral boundary elements $d_{\mathrm{Op}_{m+k}} = n_{\mathrm{Op}_{m+k-1}}$ for $m \in \{-2,-1,0,1\}$ and $k \in \{1,2,3\}$, restricted to the admissible cases $m \ge -1$ or $k = 1$ (where $\infty_{\pi/a} := +\infty + \frac{i\pi}{a}$ on the principal branch $\mathrm{Log}_0$ denotes the point at infinity of $\mathcal{D}_{-2}$).

\begin{table}[htbp]
\centering
\caption{Reference overview of concrete level pairs $(m, m+k)$ for $m \in \{-2,-1,0,1\}$ and $k \in \{1,2,3\}$ showing the lower operation $U = \mathrm{Op}_m^{(a)}$, the upper operation $O_k = \mathrm{Op}_{m+k}^{(a)}$, the bridge map $\Phi_k = f_a^{(k-1)}$, the induced upper addition $\tilde{U} = \mathrm{Op}_{m+k-1}^{(a)}$, and the neutral boundary element $d_{\mathrm{Op}_{m+k}}$ (in general for $a > 0$ and in parentheses under the calibration $a = \frac{\ln 2}{2}$).}
\label{tab:level_pairs_overview}
\vspace{0.5em}
\resizebox{\linewidth}{!}{%
\begin{tabular}{@{}cccccc@{}}
\toprule
$(m, m+k)$ & $k$ & Lower op.\ $U = \mathrm{Op}_m^{(a)}$ & Upper op.\ $O_k = \mathrm{Op}_{m+k}^{(a)}$ & Bridge map $\Phi_k$ & Induced add.\ $\tilde{U}$ \& boundary $d_{\mathrm{Op}_{m+k}}$ \\
\midrule
$(-2, -1)$ & $1$ & $\mathrm{Op}_{-2}^{(a)}$ (kaskation) & $\mathrm{Op}_{-1}^{(a)}$ (nexumtion) & $\mathrm{id}_{\mathcal{D}_{-1}}$ & $\tilde{U} = \mathrm{Op}_{-2}^{(a)}$, \; $d_{\mathrm{Op}_{-1}} = \infty_{\pi/a}$ \\
\midrule
$(-1, 0)$  & $1$ & $\mathrm{Op}_{-1}^{(a)}$ (nexumtion) & $\mathrm{Op}_{0}^{(a)} = +$ (addition) & $\mathrm{id}_{\mathcal{D}_0}$ & $\tilde{U} = \mathrm{Op}_{-1}^{(a)}$, \; $d_{\mathrm{Op}_{0}} = -\infty$ \\
$(-1, 1)$  & $2$ & $\mathrm{Op}_{-1}^{(a)}$ (nexumtion) & $\mathrm{Op}_{1}^{(a)} = \cdot$ (multipl.) & $f_a$ & $\tilde{U} = \mathrm{Op}_{0}^{(a)} = +$, \; $d_{\mathrm{Op}_{1}} = 0$ \\
$(-1, 2)$  & $3$ & $\mathrm{Op}_{-1}^{(a)}$ (nexumtion) & $\mathrm{Op}_{2}^{(a)}$ (athiktion) & $f_a^{(2)}$ & $\tilde{U} = \mathrm{Op}_{1}^{(a)} = \cdot$, \; $d_{\mathrm{Op}_{2}} = 1$ \\
\midrule
$(0, 1)$   & $1$ & $\mathrm{Op}_{0}^{(a)} = +$ (addition) & $\mathrm{Op}_{1}^{(a)} = \cdot$ (multipl.) & $\mathrm{id}_{\mathcal{D}_1}$ & $\tilde{U} = \mathrm{Op}_{0}^{(a)} = +$, \; $d_{\mathrm{Op}_{1}} = 0$ \\
$(0, 2)$   & $2$ & $\mathrm{Op}_{0}^{(a)} = +$ (addition) & $\mathrm{Op}_{2}^{(a)}$ (athiktion) & $f_a$ & $\tilde{U} = \mathrm{Op}_{1}^{(a)} = \cdot$, \; $d_{\mathrm{Op}_{2}} = 1$ \\
$(0, 3)$   & $3$ & $\mathrm{Op}_{0}^{(a)} = +$ (addition) & $\mathrm{Op}_{3}^{(a)}$ (level $3$) & $f_a^{(2)}$ & $\tilde{U} = \mathrm{Op}_{2}^{(a)}$, \; $d_{\mathrm{Op}_{3}} = e^a$ ($= \sqrt{2}$) \\
\midrule
$(1, 2)$   & $1$ & $\mathrm{Op}_{1}^{(a)} = \cdot$ (multipl.) & $\mathrm{Op}_{2}^{(a)}$ (athiktion) & $\mathrm{id}_{\mathcal{D}_2}$ & $\tilde{U} = \mathrm{Op}_{1}^{(a)} = \cdot$, \; $d_{\mathrm{Op}_{2}} = 1$ \\
$(1, 3)$   & $2$ & $\mathrm{Op}_{1}^{(a)} = \cdot$ (multipl.) & $\mathrm{Op}_{3}^{(a)}$ (level $3$) & $f_a$ & $\tilde{U} = \mathrm{Op}_{2}^{(a)}$, \; $d_{\mathrm{Op}_{3}} = e^a$ ($= \sqrt{2}$) \\
$(1, 4)$   & $3$ & $\mathrm{Op}_{1}^{(a)} = \cdot$ (multipl.) & $\mathrm{Op}_{4}^{(a)}$ (level $4$) & $f_a^{(2)}$ & $\tilde{U} = \mathrm{Op}_{3}^{(a)}$, \; $d_{\mathrm{Op}_{4}} = e^{ae^a}$ ($= 2^{1/\sqrt{2}}$) \\
\bottomrule
\end{tabular}%
}
\end{table}

\subsection{Pushforward Theorem for \texorpdfstring{$k$}{k}-Step Distributivity Defects under \texorpdfstring{$\Phi_k$}{Phi\_k}}
\label{subsec:pushforward_defects}

Having characterized $\Phi_k$ and reduced twisted distributivity to adjacent levels, it is natural to ask how the distributivity defects introduced in \cite{heiber2026} behave under the coordinate transformation $\Phi_k$ when passing from exact identities to commutator discrepancies. The following pushforward theorem shows that no genuinely new defect species arise across larger level separations: instead, the $k$-step defect reduces directly to the known single-step commutator defect.

In \cite{heiber2026}, it was shown that the failure of addition and multiplication to commute across adjacent levels $(m, m+1)$ is measured by the covariant commutator defect (spread)
$\mathrm{Sp}_{\mathrm{Op}_{m+1}^{(a)}} : \mathcal{D}_{m+1}^3 \to \mathcal{D}_{m+1}$,
uniquely defined by
\begin{equation}\label{eq:spread_1step_def}
\begin{aligned}
&\mathrm{Op}_{m+1}^{(a)}\Bigl[\mathrm{Op}_m^{(a)}[x,y], \, \mathrm{Op}_m^{(a)}[x,z]\Bigr] \\
&\qquad = \mathrm{Op}_m^{(a)}\Bigl[\mathrm{Sp}_{\mathrm{Op}_{m+1}^{(a)}}[x; y, z], \, \mathrm{Op}_{m+1}^{(a)}[y,z]\Bigr]
\end{aligned}
\end{equation}
and admitting the closed-form representation
\begin{equation}\label{eq:spread_1step_closed}
\mathrm{Sp}_{\mathrm{Op}_{m+1}^{(a)}}[x; y, z]
= \mathrm{Op}_{m+1}^{(a)}\Bigl[x, \, \mathrm{Op}_m^{(a)}\bigl[x, \, \mathrm{Op}_m^{(a)}[y,z]\bigr]\Bigr].
\end{equation}
We now extend this defect measure to arbitrary level separations $k \ge 1$ under the coordinate transformation $\Phi_k = f_a^{(k-1)}$.

\begin{definition}[$\Phi_k$-twisted $k$-step spread]\label{def:twisted_k_spread}
Let $m \in \mathbb{Z}$, $k \in \mathbb{N}$ ($k \ge 1$) with $m \ge -1$ or $k = 1$, and $\Phi_k = f_a^{(k-1)} : \mathcal{D}_{m+k} \to \mathcal{D}_{m+1}$. The \emph{$\Phi_k$-twisted $k$-step distributivity defect (spread)} $\mathrm{Sp}_{m,k}^{\Phi_k} : \mathcal{D}_{m+k}^3 \to \mathcal{D}_{m+1}$ is uniquely defined by
\begin{equation}\label{eq:spread_kstep_def}
\begin{aligned}
&\Phi_k\Bigl(\mathrm{Op}_{m+k}^{(a)}\bigl[\mathrm{Op}_{m+k-1}^{(a)}[x,y], \, \mathrm{Op}_{m+k-1}^{(a)}[x,z]\bigr]\Bigr) \\
&\qquad = \mathrm{Op}_m^{(a)}\Bigl[\mathrm{Sp}_{m,k}^{\Phi_k}[x; y, z], \, \Phi_k\bigl(\mathrm{Op}_{m+k}^{(a)}[y,z]\bigr)\Bigr]
\qquad (\forall x,y,z \in \mathcal{D}_{m+k}).
\end{aligned}
\end{equation}
\end{definition}

For $k = 1$, we have $\Phi_1 = \mathrm{id}_{\mathcal{D}_{m+1}}$, so $\mathrm{Sp}_{m,1}^{\Phi_1}$ coincides with the single-step spread $\mathrm{Sp}_{\mathrm{Op}_{m+1}^{(a)}}$ in \eqref{eq:spread_1step_def}. For arbitrary step sizes $k \ge 1$, the following pushforward theorem holds:

\begin{theorem}[Pushforward theorem for $k$-step distributivity defects]\label{thm:pushforward_spread_k}
For all $m \in \mathbb{Z}$, $k \in \mathbb{N}$ ($k \ge 1$) with $m \ge -1$ or $k = 1$, $a > 0$, and all $x,y,z \in \mathcal{D}_{m+k}$, the $\Phi_k$-twisted $k$-step spread $\mathrm{Sp}_{m,k}^{\Phi_k}[x;y,z]$ is well-defined in $\mathcal{D}_{m+1}$ and agrees both with the pushforward along $\Phi_k = f_a^{(k-1)}$ of the single-step spread at level $m+k$ and with the single-step spread at level $m+1$ in the transformed coordinates $(X,Y,Z) := (\Phi_k(x), \Phi_k(y), \Phi_k(z))$:
\begin{equation}\label{eq:pushforward_spread_identity}
\mathrm{Sp}_{m,k}^{\Phi_k}[x; y, z]
= \Phi_k\Bigl(\mathrm{Sp}_{\mathrm{Op}_{m+k}^{(a)}}[x; y, z]\Bigr)
= \mathrm{Sp}_{\mathrm{Op}_{m+1}^{(a)}}\bigl[\Phi_k(x); \Phi_k(y), \Phi_k(z)\bigr].
\end{equation}
In particular, $\mathrm{Sp}_{m,k}^{\Phi_k}$ admits the explicit operative representation
\begin{align}\label{eq:spread_kstep_closed}
\mathrm{Sp}_{m,k}^{\Phi_k}[x; y, z]
&= \Phi_k\Biggl(\mathrm{Op}_{m+k}^{(a)}\Bigl[x, \, \mathrm{Op}_{m+k-1}^{(a)}\bigl[x, \, \mathrm{Op}_{m+k-1}^{(a)}[y,z]\bigr]\Bigr]\Biggr) \notag \\
&= \mathrm{Op}_{m+1}^{(a)}\Bigl[X, \, \mathrm{Op}_m^{(a)}\bigl[X, \, \mathrm{Op}_m^{(a)}[Y,Z]\bigr]\Bigr].
\end{align}
\end{theorem}

\begin{proof}
We first verify that the right-hand side of \eqref{eq:spread_kstep_closed} is well-defined. For $x,y,z \in \mathcal{D}_{m+k}$, the transformed points $X = \Phi_k(x)$, $Y = \Phi_k(y)$, and $Z = \Phi_k(z)$ lie in $\mathcal{D}_{m+1}$. Since $\mathcal{D}_{m+1} \subseteq \mathcal{D}_m$ is closed under $\mathrm{Op}_m^{(a)}$, the element $W := \mathrm{Op}_m^{(a)}[X, \mathrm{Op}_m^{(a)}[Y,Z]]$ lies in $\mathcal{D}_m$. If $m \le -1$, then $\mathcal{D}_{m+1} = \mathbb{R} = \mathcal{D}_m$, so $W \in \mathcal{D}_{m+1}$ immediately. If $m \ge 0$, then $f_a^{(m)}$ maps $\mathcal{D}_{m+1}$ bijectively onto $(0, +\infty)$ (for $m=0$, $f_a^{(0)} = \mathrm{id}$ and $\mathcal{D}_1 = (0, +\infty)$; for $m \ge 1$, $\mathcal{D}_{m+1} = (f_a^{-(m)}(0), +\infty)$). Thus $X,Y,Z \in \mathcal{D}_{m+1}$ implies $f_a^{(m)}(X), f_a^{(m)}(Y), f_a^{(m)}(Z) > 0$, whence
\[
f_a^{(m)}(W) = f_a^{(m)}(X) + f_a^{(m)}(Y) + f_a^{(m)}(Z) > 0,
\]
and therefore $W \in \mathcal{D}_{m+1}$ for every $m \in \mathbb{Z}$. Consequently, $\mathrm{Op}_{m+1}^{(a)}[X, W] = \mathrm{Sp}_{\mathrm{Op}_{m+1}^{(a)}}[X; Y, Z] \in \mathcal{D}_{m+1}$ is well-defined.

From $\Phi_k = f_a^{(k-1)}$ and \eqref{eq:op_def_multistep}, we immediately obtain the compatibility identities
\begin{align*}
\Phi_k\bigl(\mathrm{Op}_{m+k}^{(a)}[u,v]\bigr) &= \mathrm{Op}_{m+1}^{(a)}\bigl[\Phi_k(u), \Phi_k(v)\bigr]
\qquad (\forall u,v \in \mathcal{D}_{m+k}), \\
\Phi_k\bigl(\mathrm{Op}_{m+k-1}^{(a)}[u,v]\bigr) &= \mathrm{Op}_m^{(a)}\bigl[\Phi_k(u), \Phi_k(v)\bigr]
\qquad (\forall u,v \in \mathcal{D}_{m+k}).
\end{align*}
Applying both identities to the left-hand side of \eqref{eq:spread_kstep_def} gives
\begin{align*}
\Phi_k\Bigl(\mathrm{Op}_{m+k}^{(a)}\bigl[\mathrm{Op}_{m+k-1}^{(a)}[x,y], \, &\mathrm{Op}_{m+k-1}^{(a)}[x,z]\bigr]\Bigr) \\
&= \mathrm{Op}_{m+1}^{(a)}\Bigl[\mathrm{Op}_m^{(a)}[X,Y], \, \mathrm{Op}_m^{(a)}[X,Z]\Bigr].
\end{align*}
By \eqref{eq:spread_1step_def} at level $m+1$, the right-hand side of this equality equals
\begin{align*}
\mathrm{Op}_m^{(a)}\Bigl[\mathrm{Sp}_{\mathrm{Op}_{m+1}^{(a)}}[X; Y, Z], \, &\mathrm{Op}_{m+1}^{(a)}[Y,Z]\Bigr] \\
&= \mathrm{Op}_m^{(a)}\Bigl[\mathrm{Sp}_{\mathrm{Op}_{m+1}^{(a)}}[X; Y, Z], \, \Phi_k\bigl(\mathrm{Op}_{m+k}^{(a)}[y,z]\bigr)\Bigr].
\end{align*}
Since the translation map
\[
S \longmapsto \mathrm{Op}_m^{(a)}[S, C] = f_a^{(-m)}\!\bigl(f_a^{(m)}(S) + f_a^{(m)}(C)\bigr)
\]
is injective on $\mathcal{D}_m$ for every fixed $C \in \mathcal{D}_{m+1} \subseteq \mathcal{D}_m$, comparison with \eqref{eq:spread_kstep_def} yields the second equality in \eqref{eq:pushforward_spread_identity}:
\[
\mathrm{Sp}_{m,k}^{\Phi_k}[x; y, z] = \mathrm{Sp}_{\mathrm{Op}_{m+1}^{(a)}}\bigl[\Phi_k(x); \Phi_k(y), \Phi_k(z)\bigr].
\]
Finally, combining the closed-form formula \eqref{eq:spread_1step_closed} at levels $m+1$ and $m+k$ with the compatibility of $\Phi_k$ gives
\begin{align*}
\mathrm{Sp}_{\mathrm{Op}_{m+1}^{(a)}}[X; Y, Z]
&= \mathrm{Op}_{m+1}^{(a)}\Bigl[X, \, \mathrm{Op}_m^{(a)}\bigl[X, \, \mathrm{Op}_m^{(a)}[Y,Z]\bigr]\Bigr] \\
&= \Phi_k\Biggl(\mathrm{Op}_{m+k}^{(a)}\Bigl[x, \, \mathrm{Op}_{m+k-1}^{(a)}\bigl[x, \, \mathrm{Op}_{m+k-1}^{(a)}[y,z]\bigr]\Bigr]\Biggr) \\
&= \Phi_k\Bigl(\mathrm{Sp}_{\mathrm{Op}_{m+k}^{(a)}}[x; y, z]\Bigr),
\end{align*}
completing the proof of both \eqref{eq:pushforward_spread_identity} and \eqref{eq:spread_kstep_closed}.
\end{proof}

\begin{example}[Pushforward of the $2$-step spread for $m=0, k=2$]\label{ex:pushforward_m0_k2}
We compute $\mathrm{Sp}_{0,2}^{\Phi_2}[x; y, z]$ for $a = \frac{\ln 2}{2}$ and $(x,y,z) = (2,2,4) \in \mathcal{D}_2^3$ via both routes in Theorem~\ref{thm:pushforward_spread_k}:
\begin{enumerate}
\item \emph{Via the lower level ($m+1 = 1$):} With the transformed triple
\[
(X,Y,Z) = \bigl(\Phi_2(2), \Phi_2(2), \Phi_2(4)\bigr) = (2,2,4)
\]
and the single-step spread $\mathrm{Sp}_{\mathrm{Op}_1^{(a)}}[X;Y,Z] = X \cdot (X + Y + Z)$ for addition and multiplication, we obtain
\[
\mathrm{Sp}_{0,2}^{\Phi_2}[2; 2, 4]
= \mathrm{Sp}_{\mathrm{Op}_1^{(a)}}[2; 2, 4]
= 2 \cdot (2 + 2 + 4) = 16.
\]
\item \emph{Via the upper level ($m+k = 2$) with pushforward $\Phi_2 = f_a$:} At level $2$, we have $y \cdot z = 2 \cdot 4 = 8$ and $x \cdot (y \cdot z) = 2 \cdot 8 = 16$, so the single-step spread at level $2$ evaluates to
\[
\mathrm{Sp}_{\mathrm{Op}_2^{(a)}}[2; 2, 4]
= \mathrm{Op}_2^{(a)}[2, 16]
= 2^{2 \cdot \log_2(2) \cdot \log_2(16)}
= 2^{2 \cdot 1 \cdot 4} = 256.
\]
Subsequent application of $\Phi_2$ yields $\Phi_2(256) = 2\log_2(256) = 2 \cdot 8 = 16$.
\end{enumerate}
As a consistency check on the defining equation \eqref{eq:spread_kstep_def}, the left-hand side gives
\[
\Phi_2\bigl(O_2[2 \cdot 2, \, 2 \cdot 4]\bigr)
= \Phi_2\bigl(O_2[4, 8]\bigr)
= \Phi_2\!\bigl(2^{2 \cdot 2 \cdot 3}\bigr)
= \Phi_2(2^{12}) = 24,
\]
while the right-hand side evaluates to $\mathrm{Sp}_{0,2}^{\Phi_2}[2; 2, 4] + \Phi_2(O_2[2,4]) = 16 + \Phi_2(16) = 16 + 8 = 24$.
\end{example}

\begin{remark}[Contrast with the untwisted $k$-step forward defect]\label{rem:untwisted_vs_twisted_defect}
If instead one measures the untwisted forward defect $\Delta_{m,k}^{(a)}(x;y,z) \in I_m$ without applying $\Phi_k$ in the linearizing chart $f_a^{(m)}$ via
\begin{align*}
\Delta_{m,k}^{(a)}(x;y,z)
&:= f_a^{(m)}\!\Bigl(\mathrm{Op}_m^{(a)}\bigl[\mathrm{Op}_{m+k}^{(a)}[x,y], \, \mathrm{Op}_{m+k}^{(a)}[x,z]\bigr]\Bigr) \\
&\quad - f_a^{(m)}\!\Bigl(\mathrm{Op}_{m+k}^{(a)}\bigl[x, \, \mathrm{Op}_m^{(a)}[y,z]\bigr]\Bigr),
\end{align*}
setting $u_m = f_a^{(m)}(x)$, $v_m = f_a^{(m)}(y)$, and $w_m = f_a^{(m)}(z)$ yields
\begin{align*}
\Delta_{m,k}^{(a)}(x;y,z)
&= f_a^{-(k-1)}\!\bigl(f_a^{(k-1)}(u_m)f_a^{(k-1)}(v_m)\bigr) \\
&\quad + f_a^{-(k-1)}\!\bigl(f_a^{(k-1)}(u_m)f_a^{(k-1)}(w_m)\bigr) \\
&\quad - f_a^{-(k-1)}\!\bigl(f_a^{(k-1)}(u_m)f_a^{(k-1)}(v_m + w_m)\bigr).
\end{align*}
Whereas this expression cancels to $u_m v_m + u_m w_m - u_m(v_m + w_m) = 0$ for $k = 1$ ($f_a^{(0)} = \mathrm{id}$), the nonlinear iterate $f_a^{-(k-1)}$ persists for $k \ge 2$. Passing to the $\Phi_k$-transformed coordinates $(X,Y,Z)$ simultaneously annihilates the forward defect (Corollary~\ref{cor:coordinate_transformed_dist}) and converts the dual commutator defect into the covariant pushforward of Theorem~\ref{thm:pushforward_spread_k}.
\end{remark}

\begin{remark}[Partial Lean~4 formalization]\label{rem:lean_formalization}
The following results have been verified in Lean~4 with Mathlib, without \texttt{sorry} and using only the standard axioms \texttt{propext}, \texttt{Classical.choice}, and \texttt{Quot.sound}: both directions of Theorem~\ref{thm:uniqueness_twisted_distributivity}, in linearizing coordinates and on the level domains $\mathcal{D}_m$; the formula $\tau = f_a^{(k-1)}$ for the canonical bridge map in the admissible cases; the admissibility criterion for $(c,\alpha)=(1,a)$; the sign condition on $\alpha$ on half-lines; and both parts of Lemma~\ref{lem:impossibility_diagonal}, including the reduction to Pexider's equation. The domains $\mathcal{D}_m$, the iterates $f_a^{(m)}$, and the operations $\mathrm{Op}_m^{(a)}$ are defined directly in the script. Theorems~\ref{thm:composition_law} and~\ref{thm:pushforward_spread_k} are not formalized. The script \texttt{MultiStepDistributivity.lean} is available together with its \texttt{lean-toolchain}, \texttt{lakefile.toml}, and \texttt{lake-manifest.json}.
\end{remark}

\section{Conclusion and Outlook}
\label{sec:conclusion}

The present investigation demonstrates that the algebraic coupling of non-adjacent levels $(\mathrm{Op}_m^{(a)}, \mathrm{Op}_{m+k}^{(a)})$ ($k \ge 2$) in iterated logarithmic operation hierarchies is dictated by the iterates of the logarithm itself: while untwisted and diagonal distributivity ans\"atze fail due to the incompatibility of the underlying automorphism groups (Lemma~\ref{lem:impossibility_diagonal}), Cauchy's functional equation leads to a two-parameter family, in which the canonical scale normalization (for $m \ge -1$ or $k = 1$) selects the $(k-1)$-fold shift map $\Phi_k = f_a^{(k-1)}$ together with the induced upper addition $\mathrm{Op}_{m+k-1}^{(a)}$ (Theorem~\ref{thm:uniqueness_twisted_distributivity}), obeying the three-level transitivity law $\Phi_{k+l} = \Phi_k \circ \Phi_2 \circ \Phi_l$ (or equivalently $\Phi_k \circ \Phi_l = \Phi_{k+l-1}$; Theorem~\ref{thm:composition_law}). At the same time, $\Phi_k$ transports covariant commutator defects across arbitrary level separations (Theorem~\ref{thm:pushforward_spread_k}).

Three open directions appear particularly promising for future research:
\begin{enumerate}
\item \textbf{Non-commutative and hypercomplex extensions:} A natural problem is to extend the construction from real and complex scalars to non-commutative algebras such as the quaternions $\mathbb{H}$ or Clifford algebras, clarifying the role of the continuous branch sphere $S^2 \times \mathbb{Z}$ and the Baker--Campbell--Hausdorff formula in coupling higher levels.
\item \textbf{Asymptotic behavior in the level limit $m \to \pm\infty$:} On the Riemann sphere $\widehat{\mathbb{C}}$, the sequence $\mathrm{Op}_m^{(a)}[x,y]$ does not converge pointwise for generic complex arguments; a detailed study of the resulting phase oscillations, potential Cantor bouquet structures, and renormalized limit operations will deepen the connection to complex dynamics.
\item \textbf{Modeling multi-scale aggregation processes:} Finally, shifting along $m \in \mathbb{Z}$---from extremum-driven kaskation ($m=-2$) and nexumtion ($m=-1$) through compensatory addition ($m=0$) and synergistic multiplication ($m=1$) to athiktion ($m=2$) and higher levels---offers a structured framework for multi-scale aggregation and stability models.
\end{enumerate}

\appendix
\section{Structural Context: Transported Rig Analogue and Related Structures}
\label{app:structural_context}

Corollary~\ref{cor:coordinate_transformed_dist} admits a concise order- and category-theoretic interpretation. Associating with each level $m \in \mathbb{Z}$ the thin symmetric monoidal category $\mathcal{C}_m := (\overline{\mathcal{D}}_m, \otimes_m, I_m)$ induced by the natural order $\le$, where $\overline{\mathcal{D}}_m := \mathcal{D}_m \cup \{n_{\mathrm{Op}_m}, d_{\mathrm{Op}_m}\}$, $x \otimes_m y := \mathrm{Op}_m^{(a)}[x,y]$, and $I_m := n_{\mathrm{Op}_m}$, the generator $f_a : \mathcal{C}_{m+1} \to \mathcal{C}_m$ acts, for $m \ge 0$, as a strict symmetric monoidal order isomorphism.

For adjacent levels ($k = 1$), $(\mathcal{C}_m, \otimes_m, I_m, \otimes_{m+1}, I_{m+1})$ forms a symmetric bimonoidal category (rig category) in the sense of Laplaza \cite{laplaza1972}. For $k \ge 2$ and $m \ge -1$, pulling back the monoidal structure of $\mathcal{C}_m$ along $\Phi_k = f_a^{(k-1)} : \mathcal{C}_{m+k} \to \mathcal{C}_{m+1}$ equips $\mathcal{C}_{m+k}$ with a \emph{Laplaza-inspired rig analogue transported along $\Phi_k$}: setting
\begin{align*}
y \tilde{\otimes}_{m,k} z &:= \Phi_k^{-1}\bigl(\Phi_k(y) \otimes_m \Phi_k(z)\bigr) = \mathrm{Op}_{m+k-1}^{(a)}[y,z], \\
\tilde{I}_{m,k} &:= \Phi_k^{-1}(I_m) = d_{\mathrm{Op}_{m+k}},
\end{align*}
the strict monoidal isomorphism $\Phi_k : (\mathcal{C}_{m+k}, \tilde{\otimes}_{m,k}, \tilde{I}_{m,k}) \to (\mathcal{C}_{m+1}, \otimes_m, I_m)$ translates $\Phi_k$-twisted distributivity \eqref{eq:canonical_twisted_dist} and boundary absorption $\Phi_k(x \otimes_{m+k} \tilde{I}_{m,k}) = \Phi_k(\tilde{I}_{m,k}) = I_m$ directly into the rig identities of the adjacent pairing $(\mathcal{C}_m, \otimes_m, I_m, \otimes_{m+1}, I_{m+1})$. Because the categories $\mathcal{C}_m$ are thin, all associators, unitors, symmetries, and distributors reduce to identity morphisms, so the commutativity of all transported coherence diagrams follows directly from the functional identities of Corollary~\ref{cor:coordinate_transformed_dist}.

We conclude by situating this construction relative to two related frameworks, intended purely as a comparative perspective rather than a claim of new algebraic theories:
\begin{enumerate}
\item \textbf{Non-Diophantine arithmetics (Burgin--Czachor \cite{burgin1977,czachor2016}):} Transporting a pair $(+, \cdot)$ via a \emph{single} monotone bijection $g : \mathcal{D} \to \mathbb{R}$ through $x \oplus_g y := g^{-1}(g(x)+g(y))$ and $x \otimes_g y := g^{-1}(g(x)\cdot g(y))$ corresponds for $g = f_a^{(m)}$ ($m \ge 0$) precisely to the adjacent-level slice $k = 1$, where untwisted distributivity holds. Our hierarchy extends this single-generator paradigm into a multi-scale tower in which non-adjacent levels ($k \ge 2$) are coupled across $k-1$ exponential scales by $\Phi_k = f_a^{(k-1)}$.

\item \textbf{Tropical semirings and log-sum-exp structures \cite{litvinov2001,nielsen2016}:} On the negative side of the hierarchy ($m = -1$), the operation $\mathrm{Op}_{-1}^{(a)}[x,y] = \frac{1}{a}\ln(e^{ax} + e^{ay})$ coincides with the log-sum-exp addition familiar from statistical mechanics and optimization (Maslov dequantization with temperature parameter $T = 1/a$), whose limit $a \to +\infty$ yields the tropical max-plus semiring $(\mathbb{R} \cup \{-\infty\}, \max, +)$. Whereas standard treatments consider only the pairing $(\mathrm{Op}_{-1}^{(a)}, +)$ ($m = -1, k = 1$), Example~\ref{ex:twisted_m_minus1_k2} illustrates how nexumtion also couples distributively to multiplication ($m = -1, k = 2$) via $\Phi_2 = f_a$.
\end{enumerate}

\section*{Acknowledgments}

The author dedicates this work to his sons, Haibo and Tobias. In preparing this article, the author used Google Gemini and Anthropic's Claude as interactive tools for checking statements and proofs, identifying missing hypotheses and domain restrictions, revising the text, and drafting the partial Lean~4 formalization. The author reviewed all suggested changes and assumes full responsibility for the content of the article.


\begin{thebibliography}{99}
\bibitem{aczel1966}
J.~Acz\'el, \emph{Lectures on Functional Equations and Their Applications}, Mathematics in Science and Engineering \textbf{19}, Academic Press, New York (1966).

\bibitem{belousov1968}
V.~D.~Belousov, \emph{Some remarks on the functional equation of generalized distributivity}, Aequationes Math. \textbf{1} (1968), pp.~54--65.

\bibitem{belousovhosszu1965}
V.~D.~Belousov and M.~Hossz\'u, \emph{Some reduction theorems on the functional equation of generalized distributivity}, Publ. Math. Debrecen \textbf{12} (1965), pp.~175--180.

\bibitem{bennett1915}
A.~A.~Bennett, \emph{Note on an operation of the third grade}, Ann. of Math. (2) \textbf{17} (1915), pp.~74--75.

\bibitem{burgin1977}
M.~S.~Burgin, \emph{Nonclassical models of the natural numbers}, Uspekhi Mat. Nauk \textbf{32}:6 (1977), pp.~209--210.

\bibitem{czachor2016}
M.~Czachor, \emph{Relativity of arithmetic as a fundamental symmetry of physics}, Quantum Stud.: Math. Found. \textbf{3} (2016), pp.~123--133.

\bibitem{heiber2026}
U.~Heiber, \emph{Operative Representation of Quasi-Arithmetic Means, Complex Branch Structure, and Covariant Commutator Defects in Iterated Logarithmic Operation Hierarchies}, arXiv:2611.27510 [math.FA] (2026).

\bibitem{jaramillo2021}
J.~D.~Jaramillo, \emph{Hyperoperations in exponential fields}, arXiv:2012.04093 [math.AC] (2020, revised 2021).

\bibitem{kolmogorov1930}
A.~N.~Kolmogorov, \emph{Sur la notion de la moyenne}, Atti Accad. Naz. Lincei \textbf{12} (1930), pp.~388--391.

\bibitem{laplaza1972}
M.~L.~Laplaza, \emph{Coherence for distributivity}, in: Coherence in Categories, Lecture Notes in Mathematics \textbf{281}, Springer, Berlin--Heidelberg (1972), pp.~29--65.

\bibitem{litvinov2001}
G.~L.~Litvinov, V.~P.~Maslov, and G.~B.~Shpiz, \emph{Idempotent functional analysis: An algebraic approach}, Math. Notes \textbf{69} (2001), pp.~696--729.

\bibitem{nagumo1930}
M.~Nagumo, \emph{\"Uber eine Klasse der Mittelwerte}, Jpn. J. Math. \textbf{7} (1930), pp.~71--79.

\bibitem{nielsen2016}
F.~Nielsen and K.~Sun, \emph{Guaranteed deterministic bounds on the information-theoretic measures of univariate mixtures}, IEEE Signal Process. Lett. \textbf{23}:12 (2016), pp.~1726--1730.
\end{thebibliography}
\end{document}